\documentclass[preprint,12pt]{elsarticle}

\usepackage{amsmath,amsthm,amssymb}
\usepackage{tikz}
\usepackage{comment}
\usetikzlibrary{shapes.geometric,positioning}

\allowdisplaybreaks[2]

\newtheorem{theorem}{Theorem}[section]
\newtheorem{lemma}[theorem]{Lemma}
\newtheorem{proposition}[theorem]{Proposition}
\newtheorem{corollary}[theorem]{Corollary}

\theoremstyle{definition}
\newtheorem{definition}[theorem]{Definition}

\theoremstyle{remark}

\newcommand{\one}{\mathbf 1}
\newcommand{\Gb}{\overline G}

\newcommand{\LL}{L_G}
\newcommand{\LC}{L_{\overline G}}

\DeclareMathOperator{\dist}{dist}

\journal{Linear Algebra and its Applications}

\begin{document}

\begin{frontmatter}

\title{Algebraic connectivity of complementary graphs at fixed order}

\author[aff1]{Mar\'ia I. Bueno}
\author[aff2]{Javier P\'erez}

\affiliation[aff1]{
    organization={Department of Mathematical Sciences, University of Montana, Missoula, MT, USA},
    city={Missoula},
    state={Montana},
    country={USA}
}

\affiliation[aff2]{
    organization={Department of Mathematics, University of California, Santa Barbara, CA, USA},
    city={City},
    country={Country}
}

\begin{abstract}
How small can the algebraic connectivities of a graph and its complement be at the same time?
For graphs on $n\geq 4$ vertices, we prove that the least possible value of the larger of the two is $(n-\sqrt{(n-2)^2+4})/2$.
This proves a conjecture of Barrett, Evans, Hall, and Kempton.
We also characterize all graphs that attain the bound.
For odd $n$, the minimizers are precisely the generalized bulls.
For even $n$, they also include the balanced thick-stemmed dandelions and their complements.
\end{abstract}


\end{frontmatter}

\section{Introduction}\label{sec:introduction}

Throughout the paper, all graphs are finite, simple, undirected,  and unweighted.
Let $G$ be a graph on $n\geq 2$ vertices and  $L_G$ its Laplacian matrix, defined as its degree matrix minus its adjacency matrix. 
Order the eigenvalues of $L_G$ as
\[
    0=\lambda_1(G)\le\lambda_2(G)\le\cdots\le\lambda_n(G).
\]

Fiedler \cite{Fiedler1973} called $\lambda_2(G)$ the \emph{algebraic connectivity} of $G$. 
The algebraic connectivity is positive if and only if $G$ is connected, but it also measures how well connected $G$ is.
For example, removing a single edge disconnects the path graph $P_n$. 
Its algebraic connectivity tends to zero as $n$ grows.

The complement of $G$, denoted by $\overline{G}$, has the same vertex set as $G$, and two distinct vertices are connected by an edge precisely when they are not connected by an edge in $G$.
Thus, one might expect poor connectivity in one graph to be compensated by better connectivity in the other.
Indeed, if $G$ is disconnected, then $\overline{G}$ is connected.
This motivates the following question: for a fixed number of vertices, how small can the algebraic connectivities of a graph and its complement be simultaneously?

To address this question, we define
\[
    \beta(G)=\max\{\lambda_2(G),\lambda_2(\overline{G})\}
\]
and seek to determine
\[
    \min_{|V(G)|=n}\beta(G).
\]
Since $\lambda_2(\Gb)=n-\lambda_n(G)$, a small value of $\beta(G)$ requires $L_G$ to have eigenvalues near both ends of $[0,n]$.

Afshari, Akbari, Moghaddamzadeh, and Mohar~\cite{AAMM2018} proved that $\beta(G)\geq 2/5$ for every graph on at least two vertices.
They asked for the largest constant that holds for all orders.
The path $P_4$ is isomorphic to its complement and has algebraic connectivity $2-\sqrt{2}$, so the constant can be at most $2-\sqrt{2}$.
Afshari and Akbari~\cite{AA2021} improved the lower bound to $1/2$.
Einollahzadeh and Karkhaneei~\cite{EK2021} showed that the order of
the graph matters. 
They proved that $\beta(G)\geq 1-O(n^{-1/3})$ and gave examples with $\beta(G)<1$ for every $n\geq 4$.
Thus the minimum of $\beta(G)$ tends to one as $n$ grows.

Barrett, Evans, Hall, and Kempton~\cite{BEHK2022} proposed an exact value for this minimum. 
They showed that for each $n\geq 4$ there are graphs for which
\[
   \lambda_2(G)=\lambda_2(\overline G)=\tau_n,
   \qquad
   \tau_n=\frac{n-\sqrt{(n-2)^2+4}}{2}.
\]
Their Corollary~4.6 gives two constructions that attain this value.
In Conjecture~4 they asked whether every graph of order $n$ satisfies $\beta(G)\geq\tau_n$. 
We prove this inequality and show that their constructions and their complements give every equality case.

The two constructions are known as generalized bulls and balanced thick-stemmed dandelions. 
Both start with a path on four vertices.

To construct a \emph{generalized bull}, take a path $u-a-b-v$  and an arbitrary graph $H$ on the remaining $n-4$ vertices.
Connect every vertex of $H$ to both $a$ and $b$, but to neither $u$ nor $v$.
The complement of a generalized bull is again a generalized bull, with the roles of the inner and outer vertices exchanged and $H$ replaced by $\overline{H}$.
Thus, the family is closed under complementation.

To construct a \emph{balanced thick-stemmed dandelion}, start with a path on four vertices and replace its first and third vertices with sets of $k$ vertices each, where $k\geq 1$.
This gives four sets of vertices, called cells, of sizes $k,1,k,1$, respectively.
Connect every vertex in each cell to every vertex in the next cell, and add no edges between nonconsecutive cells.
The edges within each cell are arbitrary.
The resulting graph has $2k+2$ vertices.

\begin{figure}[ht]
\centering
\begin{tikzpicture}[
    vertex/.style={
        circle,
        fill=black,
        inner sep=0pt,
        minimum size=5pt
    },
    cell/.style={
        ellipse,
        draw=black!75,
        fill=black!5,
        line width=0.8pt,
        minimum width=1.05cm,
        minimum height=0.65cm,
        inner sep=3pt
    },
    edge/.style={
        draw=black!80,
        line width=0.9pt,
        line cap=round
    },
    every node/.style={font=\small}
]

\begin{scope}

    \node[vertex,label=below:$u$] (u) at (0,0) {};
    \node[vertex,label=below:$a$] (a) at (1.25,0) {};
    \node[vertex,label=below:$b$] (b) at (2.50,0) {};
    \node[vertex,label=below:$v$] (v) at (3.75,0) {};

    \node[cell] (H) at (1.875,1.15) {$H$};

    \draw[edge] (u) -- (a) -- (b) -- (v);
    \draw[edge] (a) -- (H) -- (b);

    \node at (1.875,-0.95) {Generalized bull};

\end{scope}

\begin{scope}[xshift=6.1cm]

    \node[cell]   (V1) at (0,0)    {$k$};
    \node[vertex] (V2) at (1.45,0) {};
    \node[cell]   (V3) at (2.90,0) {$k$};
    \node[vertex] (V4) at (4.35,0) {};

    \draw[edge] (V1) -- (V2) -- (V3) -- (V4);

    \node at (2.175,-0.95) {Balanced thick-stemmed dandelion};

\end{scope}

\end{tikzpicture}
\caption{The two constructions.
A dot represents a single vertex, and an oval represents a set of
vertices with arbitrary internal edges.
A line connecting two sets indicates that every vertex in one set
is connected to every vertex in the other.
The graph $H$ may be empty, and each oval labeled $k$ contains
$k$ vertices.}
\label{fig:families}
\end{figure}
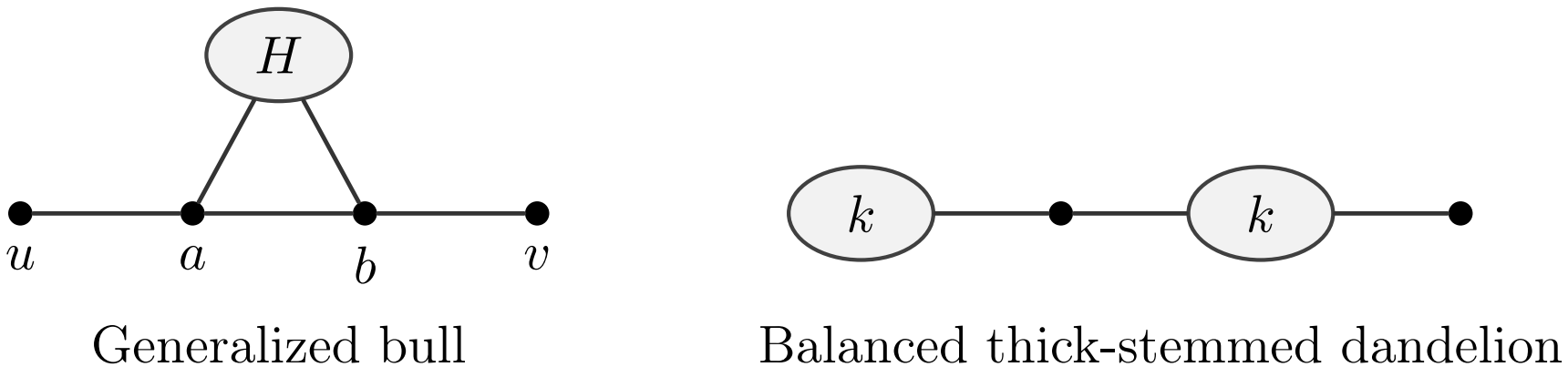

Figure~\ref{fig:families} shows the two constructions.

We prove that the conjectured lower bound holds for every $n\geq 4$ and that the constructions described above, together with their complements, account for all equality cases.

\begin{theorem}\label{main}
For each $n\ge4$,
\[
 \min_{|V(G)|=n}\beta(G)=\tau_n .
\]
Equality holds precisely for the generalized bulls, the balanced thick-stemmed dandelions, and the complements of the latter.
\end{theorem}

For $n=4$, both constructions give $P_4$. 
Since $\tau_n$ is strictly increasing, $P_4$ is the unique graph that attains the absolute minimum $2-\sqrt{2}$ over all orders $n\geq 2$. 
For $n=2,3$, at least one of $G$ and $\overline G$ is disconnected, and the other has algebraic connectivity at least one. 
The absolute minimum also follows from the sum bound of Chen, Guo, and Wang~\cite{CGW2026}.
At fixed order, our theorem gives
\[
   \min_{|V(G)|=n}\beta(G)=1-\frac{1}{n}+O(n^{-2})
   \qquad\text{as }n\to\infty.
\]

The sum of the two algebraic connectivities has a longer history.
The identity
\[
   \lambda_2(G)+\lambda_2(\overline G)
   = n-\bigl(\lambda_n(G)-\lambda_2(G)\bigr)
\]
shows that minimizing the sum is equivalent to maximizing the Laplacian spread. 
Among trees of a given order, Fan, Xu, Wang, and Liang~\cite{FXWL2008} showed that the star has the largest spread and the path has the smallest. 
For general graphs, the Laplacian spread conjecture~\cite{ZSH2011,YL2012} asserted that the spread is at most $n-1$, or equivalently, that the sum is at least one.
Zhai, Shu, and Hong~\cite{ZSH2011} proved the bound for connected graphs of diameter other than three. Afshari and Akbari~\cite{AA2019} showed that it suffices to prove it for permutation graphs.
Einollahzadeh and Karkhaneei~\cite{EK2021} proved the conjecture in full. 
Afshari~\cite{Afshari2023} later gave a proof using the square of a graph, and Li and Ji~\cite{LJ2026} gave a linear algebraic proof.

When both $G$ and $\overline G$ are connected, Chen, Guo, and
Wang~\cite{CGW2026} determined the minimum of the sum at each
order $n\geq4$. They showed that its minimizers are the generalized
dandelions and their complements, settling Conjecture~2 of
Barrett et al.~\cite{BEHK2022}. For the maximum, our theorem shows that every minimizer satisfies
$\lambda_2(G)=\lambda_2(\overline G)=\tau_n$.

Earlier work also relates algebraic connectivity to distances in a
graph. For a connected graph $G$, let $D(G)$ consist of the vertices
that have another vertex at distance at least three.
Afshari~\cite{Afshari2023} proved that
$\lambda_2(G)\geq 1-|D(G)|/n$. Barrett et al.~\cite[proof of
Proposition~2.1]{BEHK2022} observed that $D(G)$ and $D(\overline G)$
are disjoint when both graphs are connected. B.~Afshari and
M.~Afshari~\cite{AfshariAfshari2026} obtained bounds that count
vertices of eccentricity at most a prescribed distance.
In our proof we keep track of the pairs themselves. When
$\beta(G)<1$, both graphs have diameter three. Two vertices at
distance three in one graph form a dominating edge in the other. Thus
every remaining vertex is adjacent to at least one endpoint.

We then study the product $L_GL_{\Gb}$.
This matrix is particularly useful for two reasons.
Its eigenvalues are determined by those of $L_G$, while its off-diagonal entries contain information about the common neighbors of pairs of vertices in $G$ and $\Gb$.
In particular, its zero off-diagonal entries correspond precisely to pairs of vertices at distance three in either graph.
This connection allows us to translate structural properties of the graphs into spectral inequalities.

The main idea is to assume that a counterexample exists and consider one with the smallest number of vertices.
We develop conditions under which deleting a vertex produces a smaller counterexample.
To characterize the equality cases, we also study the two-dimensional common invariant subspace of $L_G$ and $L_{\Gb}$ spanned by their Fiedler vectors.
This subspace allows us to recover structural information about the original graph from the smaller graph.

These arguments reduce the proof to the case in which one of the two graphs has a unique dominating edge.
We then use the eigenvalue equations for a Fiedler vector to rule out this remaining case.

\section{Distance-three graphs}\label{sec:distance-three graphs}
Since $\tau_n<1$, we focus on graphs satisfying $\beta(G)<1$.
In this section, we show that this spectral condition imposes strong restrictions on the structure of $G$ and $\Gb$.
In particular, both graphs have diameter three, and the pairs of vertices at distance three in each graph satisfy certain structural properties.
In subsequent sections, we use these properties to compare the algebraic connectivities of graphs of different orders and to characterize the graphs that attain the lower bound.

Recall that the Laplacian matrices of a graph and its complement satisfy the identity
\begin{equation}\label{eq:complement}
    \LL+\LC=nI-J,\qquad J=\one\one^T.
\end{equation}
Their eigenvalues are related by
\[
    \lambda_i(\Gb)=n-\lambda_{n-i+2}(G),
    \qquad i=2,\ldots,n.
\]
In particular,
\begin{equation}\label{eq:lambda-complement}
    \lambda_2(\Gb)=n-\lambda_n(G).
\end{equation}

A \emph{Fiedler vector} of $G$ is a nonzero eigenvector of
$L_G$ associated with $\lambda_2(G)$ and orthogonal to $\one$.

An edge $ab$ of $G$ is called a \emph{dominating edge} if every vertex of $G$ other than $a$ and $b$ is connected by an edge to at least one of them.

The \emph{distance} between two vertices $i$ and $j$ of $G$, denoted by $\dist_G(i,j)$, is the number of edges in a shortest path connecting them. 
If no such path exists, we set $\dist_G(i,j)=\infty$.
The \emph{diameter} of a connected graph $G$ is the maximum distance between any two of its vertices.

Our first result establishes a connection between the algebraic connectivities of $G$ and $\Gb$, their diameters, and the locations of the extreme entries of their Fiedler vectors.

\begin{lemma}\label{lem:path}
Suppose that $\beta(G)<1$. Then both $G$ and $\Gb$ are connected
and have diameter three.
Moreover, if $f$ is a Fiedler vector of either graph, any two
vertices at which $f$ attains its maximum and minimum,
respectively, are at distance three in that graph.
\end{lemma}
\begin{proof}
Suppose first that $G$ is disconnected. Each connected component
of $G$ has at most $n-1$ vertices.
Recall that the largest Laplacian eigenvalue of a graph is at most
its number of vertices, as follows from \eqref{eq:lambda-complement}.
Since the Laplacian eigenvalues of $G$ are those of its connected
components, we have $\lambda_n(G)\leq n-1$. Hence,
\[
    \lambda_2(\Gb)=n-\lambda_n(G)\geq 1,
\]
which contradicts $\beta(G)<1$.
Interchanging the roles of $G$ and $\Gb$, we conclude that both
graphs are connected.

Let $f$ be a Fiedler vector of $G$ and let $u$ and $v$ be vertices
at which $f$ attains its maximum $M$ and minimum $m$, respectively.
Write $N_G(w)$ for the set of neighbors of a vertex $w$ in $G$.
Subtracting the eigenvalue equations at $u$ and $v$ gives
\begin{equation}\label{eq:extrema}
    \lambda_2(G)(M-m)=
    \sum_{i\in N_G(u)}(M-f_i)+
    \sum_{j\in N_G(v)}(f_j-m).
\end{equation}
Since $M$ and $m$ are the maximum and minimum entries of $f$,
all terms on the right-hand side are nonnegative.
If $u$ and $v$ are connected by an edge, the right-hand side
is at least $2(M-m)$.
If they have a common neighbor $w$, it is at least
\[
    (M-f_w)+(f_w-m)=M-m.
\]
In either case, we obtain $\lambda_2(G)\geq 1$, a contradiction.
Therefore, $\dist_G(u,v)\geq 3$.
The same argument applies to every Fiedler vector of $\Gb$.

It remains to show that both graphs have diameter at most three.
Let $a$ and $b$ be two vertices at distance at least three in $\Gb$.
They are not connected by an edge and have no common neighbor in $\Gb$.
Consequently, $ab$ is an edge of $G$ and every other vertex of $G$ is connected by an edge to at least one of $a$ and $b$.
Thus, $ab$ is a dominating edge of $G$.
Any two vertices of $G$ can therefore be connected by a path of length at most three, so the diameter of $G$ is at most three.
Interchanging the roles of $G$ and $\Gb$ gives the same conclusion for $\Gb$.

Combining the lower and upper bounds on the distances proves
both assertions.
\end{proof}

By Lemma~\ref{lem:path}, if $\beta(G)<1$, then both $G$ and $\Gb$ have diameter three. 
We now study the structure of the pairs of vertices at distance three in each graph. 
To this end, we introduce the following auxiliary graphs.

\begin{definition}
The \emph{distance-three graph} of $G$, denoted by $D_3(G)$,
has the same vertex set as $G$ and edge set
\[
    E(D_3(G))=\{ij:\dist_G(i,j)=3\}.
\]
For a graph $G$ with $\beta(G)<1$, we also define
\begin{equation}\label{eq:Z}
    Z_G=D_3(G)\cup D_3(\Gb).
\end{equation}
Thus, two vertices are connected by an edge in $Z_G$ if and
only if they are at distance three in either $G$ or $\Gb$.
\end{definition}

The following lemma describes the structure of the two distance-three graphs and how they interact.

\begin{lemma}\label{lem:disjoint}
Suppose that $\beta(G)<1$. Then the following statements hold.
\begin{enumerate}
    \item[\rm(a)] No vertex is non-isolated in both $D_3(G)$ and
    $D_3(\Gb)$.
    \item[\rm(b)] Both $D_3(G)$ and $D_3(\Gb)$ are bipartite.
    \item[\rm(c)] If $\dist_G(u,v)=3$ and $\dist_{\Gb}(a,b)=3$, then the subgraph of $G$ induced by $\{u,v,a,b\}$ is either the path $u-a-b-v$ or the path $u-b-a-v$.
\end{enumerate}
\end{lemma}
\begin{proof}
Let $uv$ be an edge of $D_3(G)$ and $ab$ an edge of $D_3(\Gb)$.
Since $\dist_G(u,v)=3$, the vertices $u$ and $v$ are not connected by an edge and have no common neighbor in $G$.
Since $\dist_{\Gb}(a,b)=3$, the edge $ab$ is a dominating edge of $G$.

We first show that the two pairs have no vertex in common.
Suppose, without loss of generality, that $u=a$.
Since $ab$ is a dominating edge and $v$ is not connected to $a$, it must be connected to $b$.
But then $b$ is a common neighbor of $u$ and $v$, a contradiction.
This proves the first assertion.

Since $ab$ is a dominating edge, each of $u$ and $v$ is connected to at least one of $a$ and $b$.
They cannot be connected to the same vertex, as this would give them a common neighbor.
Thus, each is connected to exactly one of $a$ and $b$.
Since $uv$ is not an edge of $G$, the subgraph induced by $\{u,v,a,b\}$ is either the path $u-a-b-v$ or the path $u-b-a-v$. 
This proves the third assertion.

Finally, fix an edge $ab$ of $D_3(\Gb)$.
By the preceding argument, every non-isolated vertex of $D_3(G)$ is connected in $G$ to exactly one of $a$ and $b$.
Partition these vertices into two sets according to whether they are connected to $a$ or to $b$.
Every edge of $D_3(G)$ has one endpoint in each set.
Assigning the isolated vertices to either set gives a bipartition of $D_3(G)$.
Interchanging the roles of $G$ and $\Gb$ shows that $D_3(\Gb)$ is also bipartite.
\end{proof}

The observation in part~(a), that no vertex is non-isolated in both
distance-three graphs, also follows from the proof of Proposition~2.1
in \cite{BEHK2022}.

For the remainder of the paper, we write
\[
    X=D_3(G),\qquad Y=D_3(\Gb),\qquad Z=X\cup Y.
\]
We call the set of non-isolated vertices of a graph its \emph{support}. 
By Lemma~\ref{lem:disjoint}, the supports of $X$ and $Y$ are disjoint.

We now describe how the vertices in these two supports are connected in $G$.

\begin{definition}
The supports of $X$ and $Y$ are \emph{aligned} if they admit bipartitions $U,V$ and $A,B$, respectively, such that every vertex of $U$ is connected in $G$ to every vertex of $A$, and every vertex of $V$ to every vertex of $B$.
There are no edges of $G$ between $U$ and $B$ or between $V$ and $A$.
\end{definition}

The following lemma gives a sufficient condition for the supports to be aligned.

\begin{lemma}\label{lem:aligned}
Suppose that $\beta(G)<1$. If either $X$ or $Y$ is connected after removing its isolated vertices, then their supports are aligned.
\end{lemma}

\begin{proof}
By symmetry, suppose that $X$ is connected after removing its isolated vertices. Let $U,V$ be the bipartition of its support, which is unique up to exchanging the two sets.

Let $a$ be a vertex in the support of $Y$.
By Lemma~\ref{lem:disjoint}, for every edge of $X$, exactly
one of its endpoints is connected to $a$ in $G$.
Thus, the neighbors and nonneighbors of $a$ in the support
of $X$ define a bipartition of this support.
By uniqueness, $a$ is connected in $G$ either to every
vertex of $U$ and none of $V$, or to every vertex of $V$
and none of $U$.

Let $A$ consist of the vertices of the support of $Y$ of
the first type, and let $B$ consist of those of the second type.
By Lemma~\ref{lem:disjoint}, every edge of $Y$ has one
endpoint in $A$ and the other in $B$.
Hence, $A,B$ form a bipartition of the support of $Y$.
By construction, the supports of $X$ and $Y$ are aligned.
\end{proof}

\section{A spectral characterization of $\beta(G)\leq\tau_n$}

In the previous section, we established several structural properties of graphs satisfying $\beta(G)<1$.
We now introduce a symmetric matrix that connects these properties with the inequality $\beta(G)\geq\tau_n$.
The eigenvalues of this matrix allow us to distinguish between graphs that satisfy the inequality and those that violate it.
Moreover, its nullspace provides information about the graphs that attain equality.
In subsequent sections, we use this matrix formulation to compare graphs of different orders through matrix inequalities.

Our goal is to prove that $\beta(G)\geq\tau_n$.
Since $\lambda_2(\Gb)=n-\lambda_n(G)$, we have
\[
    \beta(G)=\max\{\lambda_2(G),n-\lambda_n(G)\}.
\]
Thus, a graph violates the conjectured lower bound if and only if
\[
    \lambda_2(G)<\tau_n
    \qquad\text{and}\qquad
    \lambda_n(G)>n-\tau_n.
\]
This motivates the study of the two numbers $\tau_n$ and $n-\tau_n$ in relation to the spectrum of $L_G$.

A direct calculation shows that these numbers are the roots of the polynomial
\[
    p_n(t)=t^2-nt+n-2.
\]
They lie in $(0,1)$ and $(n-1,n)$, respectively.
For $n\geq 4$, the discriminant satisfies
\[
    (n-2)^2<(n-2)^2+4<(n-1)^2.
\]
Hence, the discriminant is not a perfect square, and $p_n$ is irreducible over $\mathbb{Q}$.

Since $p_n$ is irreducible over $\mathbb{Q}$, it is the minimal polynomial over $\mathbb{Q}$ of both $\tau_n$ and $n-\tau_n$.
The characteristic polynomial of $L_G$ has integer coefficients.
Thus, if either root of $p_n$ is an eigenvalue of $L_G$, then $p_n$ divides its characteristic polynomial, and the other root is also an eigenvalue of $L_G$.

To exploit these observations, consider the product
\[
    K_G:=L_GL_{\Gb}=nL_G-L_G^2,
\]
where the last equality follows from \eqref{eq:complement}
and $L_G\one=0$.
An eigenvector of $L_G$ associated with an eigenvalue $t$
is also an eigenvector of $K_G$ associated with the eigenvalue
$t(n-t)$. Since
\[
    t(n-t)-(n-2)=-p_n(t),
\]
we introduce the symmetric matrix
\[
    S_G:=K_G-(n-2)I+J.
\]
The term $J$ ensures that $\one$ is an eigenvector of $S_G$
associated with the positive eigenvalue $2$.
For any eigenvector of $L_G$ orthogonal to $\one$, with
associated eigenvalue $t$, the corresponding eigenvalue of
$S_G$ is $-p_n(t)$.

We now examine the entries of $K_G$ to relate this matrix
to the distance-three graphs introduced in the previous section.
For two distinct vertices $i$ and $j$, define
\[
    w_{ij}=
    \begin{cases}
        |N_G(i)\cap N_G(j)|, & ij\notin E(G),\\
        |N_{\Gb}(i)\cap N_{\Gb}(j)|, & ij\in E(G).
    \end{cases}
\]
In other words, $w_{ij}$ counts the common neighbors of $i$ and $j$
in whichever of $G$ and $\Gb$ they are not connected by an edge.
Direct multiplication of the two Laplacian matrices gives
\[
    (K_G)_{ij}=
    \begin{cases}
        -w_{ij}, & i\neq j,\\
        d_i(n-1-d_i), & i=j,
    \end{cases}
\]
where $d_i$ is the degree of vertex $i$ in $G$.

Let $e_i$ denote the $i$th column of the identity matrix and set
\[
    E_{ij}=(e_i-e_j)(e_i-e_j)^T.
\]
Since $K_G\one=0$, we can write
\[
    K_G=\sum_{i<j}w_{ij}E_{ij}.
\]
Substituting this expression into the definition of $S_G$ and
using the identity
\[
    \sum_{i<j}E_{ij}=nI-J,
\]
we obtain
\begin{equation}\label{S}
    S_G=2I+\sum_{i<j}(w_{ij}-1)E_{ij}.
\end{equation}

Suppose now that $\beta(G)<1$.
By Lemma~\ref{lem:path}, both $G$ and $\Gb$ have diameter three.
Thus, $w_{ij}=0$ if and only if $i$ and $j$ are at distance
three in either $G$ or $\Gb$.
Since the weights $w_{ij}$ are nonnegative integers, the
coefficient $w_{ij}-1$ in \eqref{S} is negative if and only
if $ij\in E(Z)$, in which case it equals $-1$.

The matrices $E_{ij}$ are positive semidefinite.
Consequently, \eqref{S} expresses $S_G$ as a sum of positive
semidefinite matrices minus the terms associated with the
edges of $Z$.
We exploit this representation in subsequent sections to
compare the matrices associated with graphs of different orders.

The following lemma characterizes the conditions
$\beta(G)<\tau_n$ and $\beta(G)\leq\tau_n$ in terms of the
signs of the eigenvalues of $S_G$.
It also identifies the nullspace of $S_G$ when
$\beta(G)=\tau_n$.

\begin{lemma}\label{inertia}
Suppose that both $G$ and $\Gb$ have a dominating edge.
Then the following statements hold.
\begin{enumerate}
    \item[\rm (a)] $\beta(G)<\tau_n$ if and only if $S_G$ has exactly two negative eigenvalues.
    \item[\rm (b)] $\beta(G)\leq\tau_n$ if and only if $S_G$ has exactly two nonpositive eigenvalues.
    \item[\rm (c)] If $\beta(G)=\tau_n$, then $S_G$ is positive semidefinite
    and
    \[
        \lambda_2(G)=\lambda_2(\Gb)=\tau_n.
    \]
    Moreover, the nullspace
    \[
        W_G:=\ker S_G
    \]
    is a two-dimensional common invariant subspace of $L_G$ and $L_{\Gb}$ spanned by their respective Fiedler vectors.
    The restriction of $L_G$ to $W_G$ has eigenvalues $\tau_n$ and $n-\tau_n$.
    \item[\rm (d)] If $\beta(G)>\tau_n$, then $S_G$ is nonsingular.
\end{enumerate}
\end{lemma}
\begin{proof}
Let $ab$ be a dominating edge of $G$. For any $x\in\mathbb{R}^n$
with $x_a=x_b=0$, we have
\[
    x^TL_Gx
    =\sum_{ij\in E(G)}(x_i-x_j)^2
    \geq\sum_{i\notin\{a,b\}}x_i^2
    =\|x\|^2,
\]
since every vertex other than $a$ and $b$ has at least one
neighbor in $\{a,b\}$.
The vectors satisfying $x_a=x_b=0$ form a subspace of dimension
$n-2$. Hence, by the min--max principle, $\lambda_3(G)\geq 1$.
Applying the same argument to $\Gb$, we obtain
$\lambda_3(\Gb)\geq 1$, or equivalently,
$\lambda_{n-1}(G)\leq n-1$.
Thus,
\[
    1\leq\lambda_3(G)\leq\cdots\leq\lambda_{n-1}(G)\leq n-1.
\]

Recall that $S_G\one=2\one$ and that every eigenvector of $L_G$
orthogonal to $\one$, with associated eigenvalue $t$, is also
an eigenvector of $S_G$ with associated eigenvalue $-p_n(t)$.
Since
\[
    -p_n(t)=(t-\tau_n)(n-\tau_n-t),
\]
we have $-p_n(t)>0$ for $t\in[1,n-1]$.
Consequently, only the eigenvalues
\[
    -p_n(\lambda_2(G))
    \qquad\text{and}\qquad
    -p_n(\lambda_n(G))
\]
of $S_G$ can be nonpositive.
Both are negative if and only if
\[
    \lambda_2(G)<\tau_n
    \qquad\text{and}\qquad
    \lambda_n(G)>n-\tau_n,
\]
which is equivalent to $\beta(G)<\tau_n$.
Similarly, both are nonpositive if and only if
$\beta(G)\leq\tau_n$.
This proves the first two assertions.

Now suppose that $\beta(G)=\tau_n$. Then at least one of
$\tau_n$ and $n-\tau_n$ is an eigenvalue of $L_G$.
Since $p_n$ is irreducible over $\mathbb{Q}$ and the characteristic
polynomial of $L_G$ has integer coefficients, both roots of $p_n$
must be eigenvalues of $L_G$.
Moreover, since $\tau_n<1$ and $n-\tau_n>n-1$, the bounds on
$\lambda_3(G)$ and $\lambda_{n-1}(G)$ imply that
\[
    \lambda_2(G)=\tau_n,\qquad
    \lambda_n(G)=n-\tau_n,
\]
and that both eigenvalues are simple. In particular,
$\lambda_2(\Gb)=\tau_n$.

It follows that $S_G$ is positive semidefinite and has exactly
two zero eigenvalues. Its nullspace $W_G$ is spanned by the
eigenvectors of $L_G$ associated with $\tau_n$ and $n-\tau_n$,
which are Fiedler vectors of $G$ and $\Gb$, respectively.
Since $L_G$ and $L_{\Gb}$ share an orthonormal basis of
eigenvectors, $W_G$ is invariant under both matrices.
This proves the third assertion.

The same argument shows that if $S_G$ is singular, then
$\beta(G)=\tau_n$. Thus, $S_G$ is nonsingular whenever
$\beta(G)>\tau_n$.
\end{proof}

\section{Attainment of the conjectured lower bound}

We now show that the generalized bulls and balanced thick-stemmed dandelions introduced in Section \ref{sec:introduction} attain the conjectured lower bound $\tau_n$.
For each construction, we identify a two-dimensional invariant subspace of $L_G$ on which the restriction of $L_G$ has characteristic polynomial $p_n$.
Using Lemma~\ref{inertia}, we conclude that
\[
    \lambda_2(G)=\lambda_2(\Gb)=\tau_n.
\]
The explicit description of these invariant subspaces will also be useful later when we characterize all graphs that attain the lower bound.

\begin{proposition}\label{prop:attainment}
Let $G$ be a graph on $n\geq 4$ vertices.
\begin{enumerate}
    \item If $G$ is a generalized bull constructed from the path
    $u-a-b-v$, then
    \[
        \lambda_2(G)=\lambda_2(\Gb)=\tau_n
    \]
    and
    \[
        W_G=\operatorname{span}\{e_u-e_v,e_a-e_b\}.
    \]

    \item If $G$ is a balanced thick-stemmed dandelion with cells
    $V_1,V_2,V_3,V_4$ of sizes $k,1,k,1$, respectively, then
    \[
        \lambda_2(G)=\lambda_2(\Gb)=\tau_n
    \]
    and
    \[
        W_G=\operatorname{span}\{z,w\},
    \]
    where $z$ and $w$ are constant on each cell, with values
    given by
    \[
        \begin{array}{c|rrrr}
              & V_1 & V_2 & V_3 & V_4\\ \hline
            z & 1   & 1   & -1  & -1\\
            w & 0   & k   & -1  & 0
        \end{array}
    \]
\end{enumerate}
In particular, generalized bulls, balanced thick-stemmed
dandelions, and their complements satisfy $\beta(G)=\tau_n$.
\end{proposition}

\begin{proof}
Suppose first that $G$ is a generalized bull.
Consider the orthonormal vectors
\[
    x=\frac{e_u-e_v}{\sqrt{2}},
    \qquad
    y=\frac{e_a-e_b}{\sqrt{2}}.
\]
From the construction of $G$, we obtain
\[
    L_Gx=x-y,
    \qquad
    L_Gy=-x+(n-1)y.
\]
Thus, $W=\operatorname{span}\{x,y\}$ is a two-dimensional
invariant subspace of $L_G$.
The matrix representing the restriction of $L_G$ to $W$
in the basis $\{x,y\}$ is
\[
    \begin{bmatrix}
        1 & -1\\
        -1 & n-1
    \end{bmatrix}.
\]
Its characteristic polynomial is
\[
    p_n(t)=t^2-nt+n-2.
\]
Hence, $\tau_n$ and $n-\tau_n$ are eigenvalues of $L_G$.

Since $ab$ is a dominating edge of $G$ and $uv$ is a dominating
edge of $\Gb$, the proof of Lemma~\ref{inertia} gives
\[
    \lambda_3(G)\geq 1,
    \qquad
    \lambda_{n-1}(G)\leq n-1.
\]
Together with $\tau_n<1$ and $n-\tau_n>n-1$, these inequalities
imply that
\[
    \lambda_2(G)=\tau_n,
    \qquad
    \lambda_n(G)=n-\tau_n.
\]
Therefore, $\lambda_2(\Gb)=\tau_n$ and $\beta(G)=\tau_n$.
By Lemma~\ref{inertia}, we also have
\[
    W_G=W=\operatorname{span}\{e_u-e_v,e_a-e_b\}.
\]

Suppose now that $G$ is a balanced thick-stemmed dandelion,
and let $z$ and $w$ be the vectors defined in the statement.
Since these vectors are constant on each cell, the edges within
the cells do not contribute to $L_Gz$ or $L_Gw$.
Using the edges between consecutive cells, we obtain
\[
    L_Gz=2w,
    \qquad
    L_Gw=-kz+nw.
\]
Thus, $W=\operatorname{span}\{z,w\}$ is a two-dimensional
invariant subspace of $L_G$.
The matrix representing the restriction of $L_G$ to $W$
in the basis $\{z,w\}$ is
\[
    \begin{bmatrix}
        0 & -k\\
        2 & n
    \end{bmatrix}.
\]
Since $n=2k+2$, its characteristic polynomial is
\[
    t^2-nt+2k=p_n(t).
\]
Hence, $\tau_n$ and $n-\tau_n$ are eigenvalues of $L_G$.

Every edge between $V_2$ and $V_3$ is a dominating edge of $G$,
and every edge between $V_1$ and $V_4$ is a dominating edge
of $\Gb$.
The same argument as for generalized bulls gives
\[
    \lambda_2(G)=\lambda_2(\Gb)=\tau_n.
\]
Therefore, $\beta(G)=\tau_n$ and, by Lemma~\ref{inertia},
\[
    W_G=W=\operatorname{span}\{z,w\}.
\]

Finally, since $\beta(\Gb)=\beta(G)$, the complements of
both constructions also attain $\tau_n$.
\end{proof}

Since a generalized bull exists for every $n\geq 4$,
Proposition~\ref{prop:attainment} establishes that
\[
    \min_{|V(G)|=n}\beta(G)\leq\tau_n.
\]
It remains to prove the reverse inequality and show that
the graphs in Proposition~\ref{prop:attainment} and their
complements are the only graphs that attain equality.

Proposition~\ref{prop:attainment} shows that, for a generalized
bull, the subspace $W_G$ contains vectors with only two nonzero
entries.
The following lemma establishes the converse under the assumption
that $\beta(G)=\tau_n$.
We use this characterization later to identify generalized bulls
without explicitly determining their entire invariant subspace.

\begin{lemma}\label{lem:two-sparse-distance}
Suppose that $\beta(G)=\tau_n$.
Then $G$ is a generalized bull if and only if there exist
two distinct vertices $i$ and $j$ such that $e_i-e_j\in W_G$.
\end{lemma}

\begin{proof}
If $G$ is a generalized bull, then Proposition~\ref{prop:attainment}
shows that $e_u-e_v\in W_G$.

Conversely, suppose that $z=e_i-e_j\in W_G$ for two distinct
vertices $i$ and $j$. Since $S_Gz=0$ and $\one^Tz=0$, we have
$K_Gz=(n-2)z$. Using the expressions for the entries of $K_G$,
we obtain
\[
    2(n-2)=z^TK_Gz
    =d_i(n-1-d_i)+d_j(n-1-d_j)+2w_{ij}.
\]
Since both $G$ and $\Gb$ are connected, every vertex of $G$
has degree between $1$ and $n-2$. For any degree $d$ in this
range, we have
\[
    d(n-1-d)-(n-2)=(d-1)(n-2-d)\geq 0,
\]
with equality if and only if $d=1$ or $d=n-2$.
Since $w_{ij}\geq 0$, we conclude that
\[
    w_{ij}=0,\qquad d_i,d_j\in\{1,n-2\}.
\]

We next show that $d_i=d_j$. Suppose, without loss of generality,
that $d_i=1$ and $d_j=n-2$.
If $ij\notin E(G)$, then the unique neighbor of $i$ is also
a neighbor of $j$.
If $ij\in E(G)$, then the unique neighbor of $j$ in $\Gb$
is also a neighbor of $i$ in $\Gb$.
Both cases contradict $w_{ij}=0$.

Since $W_G=W_{\Gb}$ and the family of generalized bulls is
closed under complementation, we may replace $G$ by $\Gb$
if necessary and assume that $d_i=d_j=1$.
Denote these two vertices by $u$ and $v$, and their unique
neighbors by $a$ and $b$, respectively.
Since $w_{uv}=0$, the vertices $u$ and $v$ have no common
neighbor, so $a\neq b$.

By Lemma~\ref{inertia}, $W_G$ is invariant under $L_G$.
Since $e_u-e_v\in W_G$ and
\[
    L_G(e_u-e_v)=(e_u-e_v)-(e_a-e_b),
\]
we also have $e_a-e_b\in W_G$.
These two vectors are linearly independent and
$\dim W_G=2$. Thus,
\[
    W_G=\operatorname{span}\{e_u-e_v,e_a-e_b\}.
\]

The restriction of $L_G$ to $W_G$ has eigenvalues $\tau_n$
and $n-\tau_n$, so its trace is $n$.
Computing the trace using the orthonormal basis
\[
    x=\frac{e_u-e_v}{\sqrt{2}},
    \qquad
    y=\frac{e_a-e_b}{\sqrt{2}},
\]
we obtain
\[
    n=x^TL_Gx+y^TL_Gy
    =1+\frac{d_a+d_b+2(A_G)_{ab}}{2},
\]
where $A_G$ is the adjacency matrix of $G$.
Since $d_a,d_b\leq n-2$ and $(A_G)_{ab}\leq 1$,
equality requires
\[
    d_a=d_b=n-2,\qquad (A_G)_{ab}=1.
\]
Hence, $u-a-b-v$ is a path in $G$, and every remaining vertex
is connected to both $a$ and $b$ and to neither $u$ nor $v$.
Therefore, $G$ is a generalized bull.
\end{proof}

\section{Proof of the main theorem}

By Proposition~\ref{prop:attainment}, the graphs listed in Theorem~\ref{main} attain the value $\tau_n$.
It remains to prove the lower bound and to show that these are the only graphs that attain it.

We argue by contradiction.
Suppose that Theorem~\ref{main} does not hold, and let $G$ be a counterexample of smallest order $n$.
Thus, either $\beta(G)<\tau_n$, or $\beta(G)=\tau_n$ and $G$ does not belong to any of the families listed in the theorem.
In either case,
\[
    \beta(G)\leq\tau_n<1.
\]
Hence, all the structural properties established in Section~\ref{sec:distance-three graphs} apply to $G$.

For $n=4$, Lemmas~\ref{lem:path} and~\ref{lem:disjoint} imply that the only graph satisfying $\beta(G)<1$ is $P_4$, up to isomorphism.
Since $P_4$ is a generalized bull, it is not a counterexample.
Hence, $n\geq 5$.

Our strategy is to use the minimality of $n$ to restrict the structure of the distance-three graphs $X$ and $Y$.
We first establish conditions under which deleting vertices of $G$ leads to a contradiction.
We then use the impossibility of such deletions to show that one of the distance-three graphs consists of a single edge on its support.
Consequently, one of $G$ and $\Gb$ has a unique dominating edge.
We use this property to locate the maximum and minimum entries of a Fiedler vector and obtain the final contradiction.

\subsection{Reduction to graphs of smaller order}
\label{sec:delete}

Whenever we delete vertices of $G$, we retain the endpoints
of at least one edge of $X$ and one edge of $Y$.
If $H$ is the resulting induced subgraph, these edges remain
dominating edges of $\overline{H}$ and $H$, respectively.
Thus, Lemma~\ref{inertia} applies to $H$.
Moreover, since the supports of $X$ and $Y$ are disjoint,
$H$ has at least four vertices.
By the minimality of $n$, Theorem~\ref{main} holds for $H$.

To exploit the minimality of $n$, we need to relate $\beta(G)$
to $\beta(H)$.
The spectral characterization in Lemma~\ref{inertia}
allows us to do so by comparing $S_G$ and $S_H$.
The following lemma gives a sufficient condition under which
deleting a vertex leads to a contradiction.

We write $A\succeq B$ if $A-B$ is positive semidefinite.

\begin{lemma}\label{delete}
Suppose that $\beta(G)\leq\tau_n$.
Let $i$ be a vertex of $G$ such that $H=G-i$ retains both endpoints of at least one edge of $X$ and one edge of $Y$.
Order the vertices of $G$ so that $i$ is the last vertex.
If
\begin{equation}\label{eq:deletion-inequality}
    S_G\succeq
    \begin{bmatrix}
        S_H & 0\\
        0 & 2
    \end{bmatrix},
\end{equation}
then the following statements hold.
\begin{enumerate}
    \item[\rm(i)] $\beta(H)\leq\tau_{n-1}$.

    \item[\rm(ii)] If $\beta(G)<\tau_n$, then $\beta(H)<\tau_{n-1}$.

    \item[\rm(iii)] If the lower bound and the equality characterization
    in Theorem~\ref{main} hold for $H$, then $G$ is a generalized
    bull.
\end{enumerate}
Moreover, inequality~\eqref{eq:deletion-inequality} holds
whenever $i$ is an isolated vertex of $Z$.
\end{lemma}
\begin{proof}
The retained edges of $X$ and $Y$ are dominating edges of
$\overline{H}$ and $H$, respectively.
Thus, Lemma~\ref{inertia} applies to both $G$ and $H$.

By the min--max principle, inequality~\eqref{eq:deletion-inequality}
implies that
\[
    \lambda_j(S_G)\geq
    \lambda_j(S_H\oplus[2]),
    \qquad j=1,\ldots,n,
\]
where the eigenvalues are ordered increasingly.
Consequently, if $S_G$ has two negative (nonpositive) eigenvalues,
then so does $S_H\oplus[2]$, and hence $S_H$.
By Lemma~\ref{inertia}, we obtain $\beta(H)\leq\tau_{n-1}$,
with strict inequality if $\beta(G)<\tau_n$.
This proves the first two assertions.

Suppose now that the lower bound and the equality characterization
in Theorem~\ref{main} hold for $H$.
The first two assertions imply that
\[
    \beta(G)=\tau_n,\qquad \beta(H)=\tau_{n-1}.
\]
By Lemma~\ref{inertia}, both $S_G$ and $S_H$ are positive
semidefinite and have two-dimensional nullspaces.
Since
\[
    S_G\succeq S_H\oplus[2]\succeq 0,
\]
we have
\[
    \ker S_G\subseteq\ker(S_H\oplus[2]).
\]
Both nullspaces have dimension two, so
\begin{equation}\label{eq:kernel-extension}
    W_G=W_H\oplus\{0\}.
\end{equation}
In other words, $W_G$ is obtained from $W_H$ by appending
a zero entry corresponding to the deleted vertex.

If $H$ is a generalized bull, then, by
Lemma~\ref{lem:two-sparse-distance}, there exist two distinct
vertices $u$ and $v$ of $H$ such that $e_u-e_v\in W_H$.
By \eqref{eq:kernel-extension}, the corresponding vector
also belongs to $W_G$.
Applying Lemma~\ref{lem:two-sparse-distance} to $G$ shows
that $G$ is a generalized bull.

It remains to consider the case in which $H$ is a balanced
thick-stemmed dandelion or its complement.
Since $S_G=S_{\Gb}$ and $S_H=S_{\overline{H}}$, we may
replace $G$ and $H$ by their complements if necessary
and assume that $H$ is a balanced thick-stemmed dandelion.
Let $k$ be its parameter.
If $k=1$, then $H=P_4$, which is also a generalized bull.
We may therefore assume that $k>1$.

Let $D$ be the diagonal matrix defined by
\[
    D_{jj}=
    \begin{cases}
        1, & ij\in E(G),\\
        0, & ij\notin E(G),
    \end{cases}
    \qquad j\in V(H).
\]
The principal submatrix of $L_G$ corresponding to the
vertices of $H$ is $L_H+D$.
Since $W_G$ is invariant under $L_G$,
\eqref{eq:kernel-extension} implies that $W_H$ is invariant
under $L_H+D$.
Since $W_H$ is also invariant under $L_H$, it is invariant
under $D$.

Moreover, \eqref{eq:kernel-extension} gives
\[
    \operatorname{tr}(L_G|_{W_G})
    =
    \operatorname{tr}(L_H|_{W_H})
    +\operatorname{tr}(D|_{W_H}).
\]
By Lemma~\ref{inertia}, the first two traces are $n$ and
$n-1$, respectively. Hence,
\begin{equation}\label{eq:trace-D}
    \operatorname{tr}(D|_{W_H})=1.
\end{equation}

We now show that no such diagonal matrix $D$ exists.
By Proposition~\ref{prop:attainment},
$W_H=\operatorname{span}\{z,w\}$, where $z$ and $w$
are constant on the four cells of $H$, with values
\[
    \begin{array}{c|rrrr}
          & V_1 & V_2 & V_3 & V_4\\ \hline
        z & 1   & 1   & -1  & -1\\
        w & 0   & k   & -1  & 0
    \end{array}
\]
Since $D$ preserves $W_H$, there exist scalars $\alpha$ and
$\gamma$ such that
\[
    Dz=\alpha z+\gamma w.
\]
Every entry of $z$ is nonzero, so
\[
    D_{jj}=\alpha+\gamma\frac{w_j}{z_j},
    \qquad j\in V(H).
\]
The ratios $w_j/z_j$ take three distinct values, namely
$0$, $1$, and $k$.
However, the diagonal entries of $D$ can take only the
values $0$ and $1$.
Thus, $\gamma=0$, which implies that $D=\alpha I$ with
$\alpha\in\{0,1\}$.
Consequently,
\[
    \operatorname{tr}(D|_{W_H})=2\alpha\in\{0,2\},
\]
contradicting \eqref{eq:trace-D}.
This excludes the balanced thick-stemmed dandelions with
$k>1$ and completes the proof of the third assertion.

Finally, suppose that $i$ is an isolated vertex of $Z$.
Write $w_{rs}^{G}$ and $w_{rs}^{H}$ for the weights associated
with $G$ and $H$, respectively.
Deleting a vertex cannot increase the number of common
neighbors of any pair of remaining vertices in either
graph or its complement. Hence,
\[
    w_{rs}^{G}\geq w_{rs}^{H},
    \qquad r,s\in V(H),\quad r\neq s.
\]
Moreover, since $i$ is isolated in $Z$, we have
$w_{ij}^{G}\geq 1$ for every $j\neq i$.
Using \eqref{S}, we obtain
\[
\begin{aligned}
    S_G-(S_H\oplus[2])
    &=
    \sum_{\substack{r<s\\r,s\neq i}}
    (w_{rs}^{G}-w_{rs}^{H})E_{rs}\\
    &\quad+
    \sum_{j\neq i}(w_{ij}^{G}-1)E_{ij}
    \succeq 0,
\end{aligned}
\]
where every summand is positive semidefinite.
This proves \eqref{eq:deletion-inequality}.
\end{proof}

By Lemma~\ref{delete} and the minimality of $n$, there is no vertex of $G$ whose deletion retains an edge of both $X$ and $Y$ and satisfies \eqref{eq:deletion-inequality}.
In particular, $Z$ has no isolated vertices, since deleting such a vertex satisfies both conditions.
Thus, the supports of $X$ and $Y$ form a partition of $V(G)$.

We use this observation to restrict the possible structure of $X$ and $Y$.
We first consider the case in which both graphs are stars on their supports. 
In this case, their centers and leaf sets determine a partition of $V(G)$ into four nonempty sets.

\begin{lemma}\label{stars}
Let $G$ be a counterexample to Theorem~\ref{main} of smallest order. 
Then at least one of the distance-three graphs $X$ and $Y$ is not a star on its support.
\end{lemma}
\begin{proof}
Suppose that $X$ and $Y$ are stars on their supports, with
centers $u$ and $a$ and leaf sets $V$ and $B$, respectively.
Let $k=|V|$ and $\ell=|B|$.
Since the supports of $X$ and $Y$ partition $V(G)$, we have
$n=k+\ell+2$.

Replacing $G$ by $\Gb$ and interchanging the roles of $X$ and $Y$
if necessary, we may assume that $ua\in E(G)$.
By Lemma~\ref{lem:disjoint}, for every $v\in V$ and $b\in B$,
the vertices $u,a,b,v$ induce the path $u-a-b-v$ in $G$.
Thus, every vertex of $B$ is connected to $a$ and to every
vertex of $V$, and there are no other edges between the four
sets $\{u\}$, $\{a\}$, $B$, and $V$.

We now use this structure to obtain a lower bound on the
quadratic form of $S_G$.
Since every vertex of $V$ is a common nonneighbor of $u$ and $a$,
we have $w_{ua}\geq k$.
Similarly, every vertex of $B$ is a common neighbor of $a$
and each $v\in V$, so $w_{av}\geq\ell$.

The edges of $X$ and $Y$ correspond to the negative coefficients
in \eqref{S}.
Retaining these negative terms and the nonnegative terms
associated with the pairs $ua$ and $av$, $v\in V$, gives
\begin{multline*}
    z^TS_Gz
    \geq 2\|z\|^2
        -\sum_{v\in V}(x-z_v)^2
        -\sum_{b\in B}(y-z_b)^2 \\
    +(k-1)(x-y)^2
        +(\ell-1)\sum_{v\in V}(y-z_v)^2.
\end{multline*}
where $x=z_u$ and $y=z_a$.
Completing the squares, we obtain
\begin{multline*}
    z^TS_Gz
    \geq
    \ell\sum_{v\in V}
    \left(z_v+\frac{x-(\ell-1)y}{\ell}\right)^2
    +\sum_{b\in B}(z_b+y)^2 \\
    +\frac{\ell-k}{\ell}(x+y)^2
    -2(\ell-k)y^2.
\end{multline*}

Suppose first that $k\neq\ell$.
The change of variables
\begin{align*}
    \widehat{z}_v
        &=z_v+\frac{x-(\ell-1)y}{\ell},
        && v\in V,\\
    \widehat{z}_b
        &=z_b+y,
        && b\in B,\\
    \widehat{x}&=x+y,\\
    \widehat{y}&=y
\end{align*}
is invertible. In these variables, the quadratic form on
the right-hand side becomes
\[
    \ell\sum_{v\in V}\widehat{z}_v^2
    +\sum_{b\in B}\widehat{z}_b^2
    +\frac{\ell-k}{\ell}\widehat{x}^2
    -2(\ell-k)\widehat{y}^2.
\]
Since the coefficients of $\widehat{x}^2$ and $\widehat{y}^2$
have opposite signs, this quadratic form has exactly one
negative eigenvalue and no zero eigenvalues.
By the min--max principle, $S_G$ has at most one nonpositive
eigenvalue.
This contradicts Lemma~\ref{inertia}, since
$\beta(G)\leq\tau_n$.

It remains to consider the case $k=\ell$.
In this case, $\Gb$ is a balanced thick-stemmed dandelion
with cells $B,\{u\},V,\{a\}$ of sizes $k,1,k,1$, respectively.
By Proposition~\ref{prop:attainment}, $\beta(G)=\tau_n$.
Since $G$ belongs to one of the families listed in
Theorem~\ref{main}, it is not a counterexample.

Both cases lead to a contradiction.
\end{proof}

From this point on, whenever we refer to a leaf of $X$ or $Y$, we mean a vertex of degree one in the corresponding distance-three graph.

\subsection{A deletion criterion for non-isolated vertices}

In the previous subsection, we showed that the supports of $X$
and $Y$ partition the vertex set of a smallest counterexample.
Thus, every vertex is incident to at least one edge of $Z$.

By \eqref{S}, each edge of $Z$ contributes a negative semidefinite
term to $S_G$.
To establish \eqref{eq:deletion-inequality}, we must compensate
for the negative terms associated with the edges of $Z$ incident
to the deleted vertex.

The induced-path property of Lemma~\ref{lem:disjoint} allows
us to identify two sources of positive semidefinite terms
in $S_G-(S_H\oplus[2])$, where $H=G-i$.
First, some pairs containing $i$ have weights greater than one.
Second, some pairs of remaining vertices lose a common neighbor
in $G$ or $\Gb$ when we delete $i$.

We use these two observations to derive a sufficient condition
for \eqref{eq:deletion-inequality}.
By Lemma~\ref{delete} and the minimality of $n$, this condition
cannot hold for any vertex whose deletion retains an edge
of both $X$ and $Y$.
As a consequence, we show that at least one of the two
distance-three graphs must contain a leaf.

The following lemma gives a sufficient condition for the
deletion inequality in terms of the degrees in $X$ and $Y$
and the edges of $G$ between their supports.

\begin{lemma}\label{paths}
Let $i$ be a vertex in the support of $X$, and let
$d=d_X(i)$ be its degree in $X$.
Define
\[
    T_i=\{b\in\operatorname{supp}(Y):ib\notin E(G)\}.
\]
Suppose that deleting $i$ leaves at least one edge of $X$ and that
\begin{equation}\label{eq:deletion-criterion}
    \sum_{b\in T_i}
    \frac{d_Y(b)-1}{d_Y(b)-1+d}\geq 1.
\end{equation}
Then \eqref{eq:deletion-inequality} holds.

The analogous result holds for vertices in the support of $Y$
by interchanging $G$ and $\Gb$ and the roles of $X$ and $Y$.
\end{lemma}
\begin{proof}
Let $H=G-i$ and $P=N_X(i)$.
Since the supports of $X$ and $Y$ are disjoint, the negative
terms in \eqref{S} associated with pairs containing $i$ are
precisely
\[
    -\sum_{j\in P}E_{ij}.
\]
We identify positive semidefinite terms in
$S_G-(S_H\oplus[2])$ that compensate for these negative terms.

Fix $b\in T_i$.
By the induced-path property of Lemma~\ref{lem:disjoint},
every neighbor of $b$ in $Y$ is a common neighbor of $i$
and $b$ in $G$.
Since $ib\notin E(G)$, we have
\[
    w_{ib}-1\geq d_Y(b)-1=:k_b.
\]
Moreover, for every $j\in P$, the same induced-path property
implies that $jb\in E(G)$.
Since $i$ is a common nonneighbor of $j$ and $b$ in $G$,
deleting $i$ decreases the weight $w_{jb}$ by one.

All other differences between the weights of retained pairs
are nonnegative.
Therefore,
\begin{align*}
    S_G-(S_H\oplus[2])
    &\succeq
    -\sum_{j\in P}E_{ij}
    +\sum_{b\in T_i}k_bE_{ib}
    +\sum_{b\in T_i}\sum_{j\in P}E_{bj}\\
    &=
    \sum_{j\in P}
    \left[
        -E_{ij}
        +\sum_{b\in T_i}
        \left(\frac{k_b}{d}E_{ib}+E_{bj}\right)
    \right],
\end{align*}
where we used $|P|=d$ in the last equality.

We now bound each term in the inner sum.
Completing the square gives
\begin{align*}
    \frac{k_b}{d}(z_i-z_b)^2+(z_b-z_j)^2
    &=
    \frac{k_b+d}{d}
    \left(z_b-\frac{k_bz_i+dz_j}{k_b+d}\right)^2+
    \frac{k_b}{k_b+d}(z_i-z_j)^2\\
    &\geq
    \frac{k_b}{k_b+d}(z_i-z_j)^2
\end{align*}
for every $z\in\mathbb{R}^n$.
Equivalently,
\[
    \frac{k_b}{d}E_{ib}+E_{bj}
    \succeq
    \frac{k_b}{k_b+d}E_{ij}.
\]
Combining these inequalities, we obtain
\[
    S_G-(S_H\oplus[2])
    \succeq
    \sum_{j\in P}
    \left(
        \sum_{b\in T_i}\frac{k_b}{k_b+d}-1
    \right)E_{ij}.
\]
By \eqref{eq:deletion-criterion}, the coefficient of each
$E_{ij}$ is nonnegative.
Hence,
\[
    S_G\succeq S_H\oplus[2],
\]
which proves \eqref{eq:deletion-inequality}.
The result for vertices in the support of $Y$ follows by
interchanging $G$ and $\Gb$.
\end{proof}

We now use Lemma~\ref{paths} and the minimality of $n$ to establish a restriction on the degrees in $X$ and $Y$.

\begin{corollary}\label{cor:distance-three-leaf}
In a smallest counterexample, at least one of the distance-three graphs $X$ and $Y$ contains a vertex of degree one.
\end{corollary}
\begin{proof}
Suppose that every vertex in the supports of $X$ and $Y$
has degree at least two in the corresponding distance-three graph.
Let $d$ be the minimum of these positive degrees.
By interchanging $G$ and $\Gb$ if necessary, we may assume
that there exists a vertex $i$ in the support of $X$ with
$d_X(i)=d$.

Recall that
\[
    T_i=\{b\in\operatorname{supp}(Y):ib\notin E(G)\}.
\]
By the induced-path property of Lemma~\ref{lem:disjoint},
each edge of $Y$ has exactly one endpoint connected to $i$
by an edge of $G$.
Thus, $T_i$ and $\operatorname{supp}(Y)\setminus T_i$
define a bipartition of $Y$ on its support.
Since every vertex in the support of $Y$ has degree at least
two, each nontrivial connected component of $Y$ contains
at least two vertices of $T_i$.

By the choice of $d$, we have $d_Y(b)\geq d$ for every
$b\in T_i$. Hence,
\[
    \frac{d_Y(b)-1}{d_Y(b)-1+d}
    \geq \frac{d-1}{2d-1}
    \geq \frac{1}{3},
\]
where the last inequality follows from $d\geq 2$.
Consequently, if $|T_i|\geq 3$, then
\eqref{eq:deletion-criterion} holds.
Moreover, since every vertex in the support of $X$ has
degree at least two, deleting $i$ retains at least one
edge of $X$.
By Lemmas~\ref{paths} and~\ref{delete}, this contradicts
the minimality of $n$.

Therefore, $|T_i|\leq 2$.
Since each nontrivial connected component of $Y$ contains
at least two vertices of $T_i$, we conclude that $Y$ is
connected on its support and $|T_i|=2$.

Since $Y$ is connected on its support, the supports of
$X$ and $Y$ are aligned.
Let $U,V$ and $A,B$ be bipartitions of the supports of
$X$ and $Y$, respectively, such that the edges of $G$
between the two supports are precisely the complete joins
between $U$ and $A$ and between $V$ and $B$.
We may assume that $i\in U$, so that $T_i=B$ and $|B|=2$.
Since all positive degrees in $X$ and $Y$ are at least two,
each of the four sets contains at least two vertices.

We now show that each set contains exactly two vertices.
Since $|B|=2$, every vertex $a\in A$ has degree two in $Y$.
The set corresponding to $T_i$ in the complementary
deletion criterion for $a$ is $U$.
If $|U|\geq 3$, this criterion holds because
\[
    \sum_{u\in U}
    \frac{d_X(u)-1}{d_X(u)+1}
    \geq \frac{|U|}{3}\geq 1,
\]
contradicting the minimality of $n$.
Thus, $|U|=2$.

We repeat the same argument for vertices in $V$ and $B$.
Since $|U|=2$, every vertex in $V$ has degree two in $X$,
and the deletion criterion forces $|A|=2$.
Since $|A|=2$, every vertex in $B$ has degree two in $Y$,
and the complementary deletion criterion forces $|V|=2$.
Consequently,
\[
    |U|=|V|=|A|=|B|=2.
\]

Since every vertex in the support of $X$ and $Y$ has
degree at least two, both distance-three graphs are
complete bipartite on their respective supports.
Thus, there are no edges of $G$ between $U$ and $V$,
and every vertex of $A$ is connected to every vertex of
$B$ by an edge of $G$.
Together with the alignment of the supports, this shows
that the edges of $G$ between the four sets are precisely
the complete joins along the path
\[
    U-A-B-V.
\]

Let $\mathcal{W}$ be the subspace of vectors that are
constant on each of the four sets.
Since all four sets have size two, $\mathcal{W}$ is
invariant under $L_G$, and the restriction of $L_G$
to $\mathcal{W}$ is represented by $2L_{P_4}$.
Its smallest positive eigenvalue is
\[
    2\lambda_2(P_4)=2(2-\sqrt{2})>1.
\]
The orthogonal complement of $\mathcal{W}$ is also invariant
under $L_G$.
Every vertex has at least two neighbors outside its own set,
and the Laplacian contributions from edges within each set
are positive semidefinite.
Hence, all eigenvalues of the restriction of $L_G$ to
$\mathcal{W}^{\perp}$ are at least two.

We conclude that
\[
    \lambda_2(G)=2(2-\sqrt{2})>1,
\]
contradicting $\beta(G)<1$.
Therefore, at least one of $X$ and $Y$ contains a vertex
of degree one.
\end{proof}

We conclude this subsection with another consequence of Lemma~\ref{paths}.
Let $i$ be a leaf of $X$ in a smallest counterexample, and suppose that deleting $i$ leaves at least one edge of $X$.
Since $d_X(i)=1$, every vertex $b\in T_i$ with $d_Y(b)\geq 2$ contributes at least $1/2$ to the sum in \eqref{eq:deletion-criterion}.
Thus, if $T_i$ contained two such vertices, we could apply Lemma~\ref{delete} and contradict the minimality of $n$.
Consequently, $T_i$ contains at most one vertex of degree at least two in $Y$.
The analogous statement holds for leaves of $Y$.

\subsection{Aligned distance-three graphs}

In the previous subsection, we showed that at least one of the distance-three graphs of a smallest counterexample contains a leaf.
We now use this result and the deletion criterion in Lemma~\ref{paths} to study the case in which the supports of $X$ and $Y$ are aligned.
Our goal is to show that, in this case, one of the two distance-three graphs must be a star on its support.

We first establish a result that does not require alignment.
Neither $X$ nor $Y$ can have a connected component consisting of a single edge unless that edge is the only edge of the graph.

\begin{lemma}\label{isoedge}
In a smallest counterexample, if either $X$ or $Y$ contains
a connected component consisting of a single edge, then
this is the only edge of that distance-three graph.
\end{lemma}

\begin{proof}
By symmetry, it suffices to consider the case in which
$ij\in E(X)$ forms a connected component of $X$.
Suppose that $X$ contains another edge, and let $H=G-\{i,j\}$.
Then at least one edge of each of $X$ and $Y$ survives
the deletion.

Order the vertices of $G$ so that $i$ and $j$ are the last two.
Since $ij$ is the only edge of $Z$ incident to either $i$ or $j$,
all coefficients in \eqref{S} associated with pairs joining
$\{i,j\}$ and $V(H)$ are nonnegative.
Moreover, deleting $i$ and $j$ cannot increase the weights
of pairs of remaining vertices.
Consequently, \eqref{S} gives
\begin{equation}\label{eq:two-vertex-deletion}
    S_G\succeq S_H\oplus(2I_2-L_{K_2})=:B.
\end{equation}
The second diagonal block of $B$ is positive semidefinite,
since
\[
    2I_2-L_{K_2}
    =
    \begin{bmatrix}
        1 & 1\\
        1 & 1
    \end{bmatrix}.
\]
Its nullspace is spanned by $(1,-1)^T$.

By the minimality of $n$, we have $\beta(H)\geq\tau_{n-2}$.
Lemma~\ref{inertia} then implies that $S_H$ has at most one
negative eigenvalue.
Hence, $B$ has at most one negative eigenvalue.
By \eqref{eq:two-vertex-deletion} and the min--max principle,
$S_G$ also has at most one negative eigenvalue.
Since $\beta(G)\leq\tau_n$, Lemma~\ref{inertia} gives
$\beta(G)=\tau_n$.
In particular, $W_G=\ker S_G$ has dimension two.

Suppose first that $\beta(H)>\tau_{n-2}$.
By Lemma~\ref{inertia}, $S_H$ is nonsingular.
Since $W_G$ has dimension two and the negative eigenspace
of $B$ has dimension at most one, there exists a nonzero
vector $z\in W_G$ orthogonal to the negative eigenspace of $B$.
By \eqref{eq:two-vertex-deletion},
\[
    0=z^TS_Gz\geq z^TBz\geq 0.
\]
Thus, $z^TBz=0$.
Since $z$ is orthogonal to the negative eigenspace of $B$,
we conclude that $z\in\ker B$.
Moreover, since $S_H$ is nonsingular,
\[
    \ker B=\operatorname{span}\{e_i-e_j\}.
\]
It follows that $e_i-e_j\in W_G$.
By Lemma~\ref{lem:two-sparse-distance}, $G$ is a generalized
bull, contradicting our assumption that $G$ is a counterexample.

It remains to consider the case $\beta(H)=\tau_{n-2}$.
By Lemma~\ref{inertia}, $S_H$ is positive semidefinite and
$W_H=\ker S_H$ has dimension two.
Thus, $B$ is positive semidefinite, and
\eqref{eq:two-vertex-deletion} implies that
\[
    W_G\subseteq\ker B
    =W_H\oplus\operatorname{span}\{(1,-1)^T\}.
\]

Consider the coordinate projection
\[
    \pi:W_G\longrightarrow W_H,\qquad
    z\longmapsto z|_{V(H)}.
\]
If $\pi$ is not injective, then $W_G$ contains a nonzero
vector supported on $\{i,j\}$.
The description of $\ker B$ implies that
$e_i-e_j\in W_G$.
As before, Lemma~\ref{lem:two-sparse-distance} gives a
contradiction.

We may therefore assume that $\pi$ is injective.
Since both $W_G$ and $W_H$ have dimension two,
$\pi$ is also surjective.

By the minimality of $n$, $H$ belongs to one of the families
listed in Theorem~\ref{main}.
We claim that $H$ contains an induced path $P_4$ with the
following property: for any two distinct vertices $r$ and $t$
of the path, there exists a vector $w\in W_H$ such that
$w_r\neq w_t$.

If $H$ is a generalized bull, we take its defining path.
The explicit basis of $W_H$ in Proposition~\ref{prop:attainment}
shows that the property holds.
If $H$ is a balanced thick-stemmed dandelion, we choose one
vertex from each of its four cells.
The coordinate pairs of the two basis vectors of $W_H$
on these vertices are
\[
    (1,0),\qquad (1,k),\qquad (-1,-1),\qquad (-1,0).
\]
These pairs are distinct.
The same property holds for the complement of a balanced
thick-stemmed dandelion, since the complement of $P_4$
is isomorphic to $P_4$ and $W_H=W_{\overline H}$.

Let $Q$ denote such an induced path in $H$.
Fix $s\in\{i,j\}$ and partition the vertices of $Q$ into
two sets,
\begin{align*}
    C_s&=N_G(s)\cap V(Q),\\
    I_s&=V(Q)\setminus C_s.
\end{align*}
We show that $C_s$ is a clique and $I_s$ is an independent set.

Suppose that $C_s$ contains two vertices $r$ and $t$ that
are not connected by an edge.
Since $s$ is a common neighbor of $r$ and $t$ in $G$,
\[
    w_{rt}^G-w_{rt}^H\geq 1.
\]
Similarly, if $I_s$ contains two vertices $r$ and $t$
connected by an edge, then $s$ is a common neighbor of
$r$ and $t$ in $\Gb$, and the same inequality holds.

In either case, the rank-one decomposition in \eqref{S}
gives
\[
    S_G-B\succeq E_{rt}.
\]
Since $W_G\subseteq\ker B$, for every $z\in W_G$ we have
\[
    0=z^T(S_G-B)z
    \geq z^TE_{rt}z
    =(z_r-z_t)^2.
\]
Hence, $z_r=z_t$ for every $z\in W_G$.
Since $\pi$ is surjective, this implies that
$w_r=w_t$ for every $w\in W_H$.
This contradicts the choice of $Q$.

Therefore, $C_s$ is a clique and $I_s$ is an independent set.
The only partition of the vertices of $P_4$ into a clique
and an independent set places the two inner vertices in
the clique and the two endpoints in the independent set.
Consequently, both $i$ and $j$ are connected by an edge
of $G$ to the two inner vertices of $Q$.
In particular, $i$ and $j$ have a common neighbor in $G$,
contradicting $ij\in E(X)$.

This completes the proof.
\end{proof}

We now combine Lemma~\ref{isoedge} with the deletion criterion
in Lemma~\ref{paths} and the existence of a leaf in at least
one of the distance-three graphs.
When the supports of $X$ and $Y$ are aligned, these results
force one of the two graphs to be a star on its support.

\begin{theorem}\label{aligned}
Let $G$ be a counterexample to Theorem~\ref{main} of smallest order. 
If the supports of $X$ and $Y$ are aligned, then at least one of these two graphs is a star on its support.
\end{theorem}

\begin{proof}
Since the supports of $X$ and $Y$ are aligned, there exist
bipartitions $U,V$ and $A,B$ of their respective supports
such that the edges of $G$ between the two supports are
precisely the complete joins between $U$ and $A$ and
between $V$ and $B$.

If any of these four sets contains a single vertex, then the
corresponding distance-three graph is a star on its support.
We may therefore assume that
\[
    |U|,|V|,|A|,|B|\geq 2.
\]
In particular, deleting any leaf of $X$ or $Y$ retains at
least one edge of the corresponding graph.

By Corollary~\ref{cor:distance-three-leaf}, at least one of
the four sets contains a leaf.
We first show that each set contains a leaf.

Suppose that $i\in U$ is a leaf of $X$.
Since $T_i=B$, the deletion criterion
\eqref{eq:deletion-criterion} implies that $B$ contains
at most one vertex of degree at least two in $Y$.
Since $|B|\geq 2$ and every vertex of $B$ has positive degree
in $Y$, at least one vertex of $B$ is a leaf of $Y$.
Applying the complementary deletion criterion to this leaf
shows that $V$ contains a leaf of $X$.
Similarly, a leaf in $V$ implies the existence of a leaf
in $A$, and a leaf in $A$ implies the existence of a leaf
in $U$.
Thus, the existence of a leaf propagates through the four sets
in the order
\[
    U\longrightarrow B\longrightarrow V
    \longrightarrow A\longrightarrow U.
\]
Since at least one of these sets contains a leaf, all four
sets contain a leaf.

We next show that a leaf of $X$ in $U$ has no neighbor
in $V$ in the graph $G$.
Let $i\in U$ be a leaf of $X$, and let $j\in V$ be its
unique neighbor in $X$.
Suppose that $i$ has a neighbor $v\in V$ in $G$.

By alignment, $v$ is a neighbor of every vertex of $B$ in $G$.
Thus, for every $b\in B$, the vertex $v$ is a common neighbor
of $i$ and $b$ in $G$.
Moreover, every neighbor of $b$ in $Y$ belongs to $A$ and
is also a common neighbor of $i$ and $b$ in $G$.
Since $v\notin A$, we obtain
\[
    w_{ib}\geq d_Y(b)+1.
\]
Consequently,
\[
    w_{ib}-1\geq d_Y(b)\geq 1.
\]

On the other hand, $jb$ is an edge of $G$, and $i$ is a
common nonneighbor of $j$ and $b$ in $G$.
Hence, deleting $i$ decreases the weight $w_{jb}$ by one.

Let $H=G-i$ and choose two distinct vertices $b_1,b_2\in B$.
Since $i$ is a leaf of $X$, the only negative term in
\eqref{S} associated with a pair containing $i$ is $-E_{ij}$.
Retaining this term and the four positive terms identified
above gives
\begin{align*}
    S_G-(S_H\oplus[2])
    &\succeq -E_{ij}
        +E_{ib_1}+E_{b_1j}
        +E_{ib_2}+E_{b_2j}\\
    &\succeq -E_{ij}
        +\frac{1}{2}E_{ij}
        +\frac{1}{2}E_{ij}\\
    &=0,
\end{align*}
where the second inequality follows from the matrix inequality
used in the proof of Lemma~\ref{paths}.
Thus, \eqref{eq:deletion-inequality} holds.
By Lemma~\ref{delete}, this contradicts the minimality of $n$.

We conclude that no leaf of $X$ in $U$ has a neighbor
in $V$ in $G$.
Interchanging the roles of $U$ and $V$ and those of $A$ and $B$,
we obtain the analogous conclusion for leaves of $X$ in $V$.

Finally, choose two leaves of $X$, say $i\in U$ and $r\in V$.
By the preceding argument,
\[
    N_G(i)\cap V=\emptyset,
    \qquad
    N_G(r)\cap U=\emptyset.
\]
Thus, $i$ and $r$ are not connected by an edge in $G$
and have no common neighbor in $U\cup V$.
By alignment, they have no common neighbor in $A\cup B$ either.
Since the supports of $X$ and $Y$ partition $V(G)$,
we conclude that $i$ and $r$ have no common neighbor in $G$.

Since $G$ has diameter three, we have
\[
    \dist_G(i,r)=3.
\]
Therefore, $ir$ is an edge of $X$.
Since both $i$ and $r$ are leaves of $X$, this edge forms
a connected component of $X$.
However, $|U|,|V|\geq 2$, so $X$ contains another edge.
This contradicts Lemma~\ref{isoedge}.
\end{proof}

\subsection{Existence of a unique dominating edge}

By Theorem~\ref{aligned}, if the supports of $X$ and $Y$
are aligned, then at least one of these graphs is a star
on its support. Recall that the supports are aligned
whenever one of the two graphs is connected on its support.

We now show that, in a smallest counterexample, one of $X$
and $Y$ consists of a single edge on its support. Since the
edges of $X$ and $Y$ correspond to the dominating edges of
$\Gb$ and $G$, respectively, it follows that one of $G$
and $\Gb$ has a unique dominating edge.

The deletion criterion rules out all but one configuration
in which the star has at least two leaves. In the remaining
case, the vertices fall into six parts, and the proof
determines all edges between distinct parts. We first show
that every graph with this structure satisfies
$\beta(G)>\tau_n$.

\begin{lemma}\label{lem:six-parts}
Suppose that $V(G)$ has a partition
\[
    \{u\},\quad \{a\},\quad B,\quad \{v_*\},\quad U',\quad V',
\]
where $|B|=\ell\ge 2$, $|U'|=x\ge 1$, and $|V'|=y\ge 1$.
Suppose that the following pairs of parts are completely joined:
\[
    \{u\},\{a\};\qquad
    \{a\},B;\qquad
    \{a\},U';\qquad
    B,\{v_*\};\qquad
    B,V';\qquad
    U',V'.
\]
There are no edges between any other pair of parts. The edges within
each part are arbitrary. Then $\beta(G)>\tau_n$, where
$n=3+\ell+x+y$.
\end{lemma}

\begin{proof}
The vectors that are constant on each part form an invariant subspace
of $L_G$. In the indicated order, the quotient matrix is
\[
Q=
\begin{pmatrix}
 1  & -1         & 0    & 0  & 0   & 0\\
 -1 & \ell+x+1   & -\ell& 0  & -x  & 0\\
 0  & -1         & y+2  & -1 & 0   & -y\\
 0  & 0          & -\ell& \ell & 0 & 0\\
 0  & -1         & 0    & 0  & y+1 & -y\\
 0  & 0          & -\ell& 0  & -x  & \ell+x
\end{pmatrix}.
\]
Write $F(t)=\det(tI-Q)/t$. On the common invariant subspace
orthogonal to $\mathbf 1$ within the space of part-constant vectors,
$L_{\overline G}=nI-L_G$. Thus the five nonzero quotient eigenvalues
of $\overline G$ have monic polynomial $-F(n-t)$.

Suppose that $\beta(G)\le\tau_n$. We first locate the quotient
eigenvalues relative to $\tau_n$. In both $G$ and $\overline G$,
every part has external degree at least one. On vectors supported
on one part whose coordinates sum to zero, the Laplacian acts as
the Laplacian within that part plus its external degree times the
identity. Hence every positive eigenvalue below one belongs to the
quotient. Moreover, both graphs have a dominating edge. In $G$ we
may take $ab$ for any $b\in B$, and in $\overline G$ we may take
$uv_*$. By the argument in Lemma~3.1, the third Laplacian eigenvalue
of each graph is at least one. Thus, in each graph, the smallest
positive quotient eigenvalue is at most $\tau_n$ and the other four
are at least one. Since $\tau_n<1$, we obtain
\[
    F(\tau_n)\ge 0,\qquad F(n-\tau_n)\le 0.
\]

Let $Tt+D$ be the remainder when $F(t)$ is divided by
$p_n(t)=t^2-nt+n-2$. Since $\tau_n$ and $n-\tau_n$ are the roots
of $p_n$, the two signs above give
\[
    (n-2\tau_n)T=F(n-\tau_n)-F(\tau_n)\le 0.
\]
In particular, $T\le 0$. Expanding the determinant gives
\[
    T=\ell(xy-2)+xy(x+y+4)+2(x+y+1).
\]
If $xy\ge 2$, this expression is positive. It remains to consider
$x=y=1$. In this case the remainder is
\[
    (12-\ell)t-\ell^2+2\ell-9.
\]
For $\ell<12$ its slope is positive. For $\ell\ge 12$ its value at
$\tau_n$ is negative. Both cases contradict the inequalities above.
\end{proof}

\begin{theorem}\label{single}
Let $G$ be a counterexample to Theorem~\ref{main} of smallest
order. Then one of the distance-three graphs $X$ and $Y$
consists of a single edge on its support, and the other is
not a star on its support.
In particular, one of $G$ and $\Gb$ has a unique dominating edge.
\end{theorem}

\begin{proof}
We first show that the supports of $X$ and $Y$ are aligned.
Recall that this holds whenever at least one of the two
graphs is connected on its support.
Suppose, therefore, that both graphs are disconnected on
their supports.

By Lemma~\ref{isoedge}, neither $X$ nor $Y$ has a connected
component consisting of a single edge.
By Corollary~\ref{cor:distance-three-leaf}, at least one of
the two graphs contains a leaf.
By symmetry, we may assume that $i$ is a leaf of $X$.

Suppose that some nontrivial connected component of $Y$
contains no leaf.
Every vertex in this component then has degree at least two.
By the induced-path property of Lemma~\ref{lem:disjoint},
the neighbors and nonneighbors of $i$ in $G$ define a
bipartition of this component.
Since each bipartition class contains at least two vertices,
$T_i$ contains at least two vertices of degree at least two
in $Y$.
Thus, \eqref{eq:deletion-criterion} holds.
Since deleting $i$ retains an edge of $X$, Lemma~\ref{delete}
contradicts the minimality of $n$.

Consequently, every nontrivial connected component of $Y$
contains a leaf.
Applying the same argument with the roles of $X$ and $Y$
interchanged shows that every nontrivial connected component
of $X$ also contains a leaf.

Let $p$ and $q$ denote the numbers of nontrivial connected
components of $X$ and $Y$, respectively.
By assumption, $p,q\geq 2$.
From each component of $X$, choose a leaf $x_i$ and its
unique neighbor $x'_i$, for $i=1,\ldots,p$.
Similarly, from each component of $Y$, choose a leaf $y_j$
and its unique neighbor $y'_j$, for $j=1,\ldots,q$.
Since none of these components consists of a single edge,
\[
    d_X(x'_i)\geq 2,
    \qquad
    d_Y(y'_j)\geq 2.
\]

Define the matrix $M\in\{0,1\}^{p\times q}$ by
\[
    M_{ij}=
    \begin{cases}
        1, & x_i y'_j\notin E(G),\\
        0, & x_i y'_j\in E(G).
    \end{cases}
\]
We use the deletion criterion to restrict the number of
ones in each row and the number of zeros in each column.

If $M_{ij}=1$, then $y'_j\in T_{x_i}$.
Since $x_i$ is a leaf of $X$ and $d_Y(y'_j)\geq 2$,
each such vertex contributes at least $1/2$ to the sum in
\eqref{eq:deletion-criterion}.
By minimality, each row of $M$ contains at most one entry
equal to one.

On the other hand, by the induced-path property of
Lemma~\ref{lem:disjoint},
\[
    x_i y'_j\in E(G)
    \quad\Longleftrightarrow\quad
    x'_i y_j\in E(G).
\]
Thus, if $M_{ij}=0$, then $x'_i$ belongs to the set of
vertices used in the complementary deletion criterion
for the leaf $y_j$.
Since $d_X(x'_i)\geq 2$, the same argument shows that
each column of $M$ contains at most one entry equal to zero.

Counting the ones by rows and the zeros by columns, we obtain
\[
    pq\leq p+q,
\]
or, equivalently,
\[
    (p-1)(q-1)\leq 1.
\]
Since $p,q\geq 2$, we must have $p=q=2$.
Moreover, each row and each column contains exactly one
entry equal to one.
After relabeling the components, we may assume that
\[
    M=
    \begin{bmatrix}
        1 & 0\\
        0 & 1
    \end{bmatrix}.
\]

In each component of $X$ and $Y$, label its two bipartition
classes so that the first class contains the selected leaf.
By the induced-path property, adjacency in $G$ between
vertices in opposite supports reverses along every edge
of either distance-three graph.
Since each component is connected, the entry $M_{ij}$
determines all edges of $G$ between the corresponding
components of $X$ and $Y$.

Interchanging the two bipartition classes of the second
component of $X$ reverses the entries in the second row
of this pattern.
Similarly, interchanging the two classes of the second
component of $Y$ reverses the entries in the second column.
The resulting pattern is
\[
    \begin{bmatrix}
        1 & 0\\
        0 & 1
    \end{bmatrix}
    \longrightarrow
    \begin{bmatrix}
        1 & 0\\
        1 & 0
    \end{bmatrix}
    \longrightarrow
    \begin{bmatrix}
        1 & 1\\
        1 & 1
    \end{bmatrix}.
\]
Since all four entries now agree, we can combine the
bipartition classes of the components to obtain aligned
bipartitions of the supports of $X$ and $Y$.

By Theorem~\ref{aligned}, at least one of the two graphs
is a star on its support.
This contradicts our assumption that both graphs are
disconnected on their supports.
Therefore, at least one of the two graphs is connected
on its support, and the supports of $X$ and $Y$ are aligned.

We now show that one of the two distance-three graphs
consists of a single edge.
By Theorem~\ref{aligned} and symmetry, we may assume that
$Y$ is a star with center $a$ and leaf set $B$.
Let $U,V$ be the bipartition classes of the support of $X$,
labeled so that the edges of $G$ between the two supports
are precisely the complete joins between $U$ and $\{a\}$
and between $V$ and $B$.

By Lemma~\ref{stars}, $X$ is not a star on its support.
Hence, $|U|,|V|\geq 2$, and deleting any leaf of $X$
retains at least one edge of $X$.

Suppose that $|B|\geq 2$.
For each $v\in V$, let $m_v$ denote the number of vertices
in $U$ that are not connected to $v$ by an edge of $G$.
Since every vertex of $V$ has a neighbor in $X$, we have
$m_v\geq 1$.

Fix $b\in B$.
Since $b$ is a leaf of $Y$, the only negative term in
\eqref{S} associated with a pair containing $b$ is $-E_{ba}$.

For each $v\in V$, the pair $bv$ is an edge of $G$.
Every nonneighbor of $v$ in $U$ is also a nonneighbor of $b$.
Hence,
\[
    w_{bv}-1\geq m_v-1.
\]
Moreover, $av$ is not an edge of $G$, and $b$ is a common
neighbor of $a$ and $v$.
Thus, deleting $b$ decreases the weight $w_{av}$ by one.

Suppose that there exist two distinct vertices
$v_1,v_2\in V$ such that $m_{v_1},m_{v_2}\geq 2$.
Let $H=G-b$.
Using the matrix inequality from the proof of
Lemma~\ref{paths}, we obtain
\begin{align*}
    S_G-(S_H\oplus[2])
    &\succeq -E_{ba}
        +E_{bv_1}+E_{v_1a}
        +E_{bv_2}+E_{v_2a}\\
    &\succeq -E_{ba}
        +\frac12 E_{ba}
        +\frac12 E_{ba}\\
    &=0.
\end{align*}
Since $|B|\geq 2$, deleting $b$ retains an edge of $Y$.
It also retains every edge of $X$.
By Lemma~\ref{delete}, this contradicts the minimality of $n$.

Consequently, at most one vertex $v\in V$ satisfies $m_v\geq 2$.
Since $|V|\geq 2$, there exists a vertex $v\in V$ such that
$m_v=1$.
Let $u\in U$ be its unique nonneighbor in $U$ in the graph $G$.
Since $v$ has positive degree in $X$, the pair $uv$ must
be its unique incident edge in $X$.

We claim that $u$ has no neighbor in $U$ in the graph $G$.
Indeed, since $v$ is connected by an edge of $G$ to every
vertex of $U\setminus\{u\}$, any neighbor of $u$ in $U$
would be a common neighbor of $u$ and $v$.
This contradicts $uv\in E(X)$.

By alignment, $a$ is the only neighbor of $u$ in the
support of $Y$.
Suppose first that $u$ has a neighbor $z\in V$ in $G$.
Then $vz\notin E(G)$, since otherwise $z$ would
be a common neighbor of $u$ and $v$.

Every vertex of $B$ is a common neighbor of $v$ and $a$
and a common neighbor of $v$ and $z$.
Since neither $va$ nor $vz$ is an edge of $G$, we obtain
\[
    w_{va}-1\geq |B|-1\geq 1,
    \qquad
    w_{vz}-1\geq |B|-1\geq 1.
\]
Furthermore, $au$ and $zu$ are edges of $G$, and $v$
is a common nonneighbor of the endpoints of each edge.
Deleting $v$ therefore decreases both $w_{au}$ and $w_{zu}$
by one.

Since $v$ is a leaf of $X$, the only negative term in
\eqref{S} associated with a pair containing $v$ is $-E_{vu}$.
Let $H=G-v$. As before, we obtain
\begin{align*}
    S_G-(S_H\oplus[2])
    &\succeq -E_{vu}
        +E_{va}+E_{au}
        +E_{vz}+E_{zu}\\
    &\succeq -E_{vu}
        +\frac12 E_{vu}
        +\frac12 E_{vu}\\
    &=0.
\end{align*}
Since deleting $v$ retains an edge of both $X$ and $Y$,
Lemma~\ref{delete} again contradicts the minimality of $n$.

It remains to consider the case in which $u$ has no neighbor in
$V$ in $G$. Put $U'=U\setminus\{u\}$. Every vertex of $U'$ has a
vertex at distance three in $V$. Each such vertex of $V$ is
nonadjacent in $G$ both to $u$ and to the corresponding vertex of
$U'$, so it has at least two nonneighbors in $U$. Since $U'$ is
nonempty and at most one vertex of $V$ has this property, there
is a unique such vertex $v_*$. Its distance in $G$ from every
vertex of $U'$ is three.

Put $V'=V\setminus\{v_*\}$. Each vertex of $V'$ has $u$ as its
only nonneighbor in $U$, so $U'$ and $V'$ are completely joined
in $G$. It follows that $v_*$ has no neighbor in $V'$ in $G$.
Indeed, such a neighbor would be a common neighbor of $v_*$ and
every vertex of $U'$.

By alignment and the adjacencies just established, the six parts
\[
    \{u\},\quad \{a\},\quad B,\quad \{v_*\},\quad U',\quad V'
\]
satisfy the hypotheses of Lemma~\ref{lem:six-parts}. Indeed,
$|B|\ge 2$, and both $U'$ and $V'$ are nonempty because
$|U|,|V|\ge 2$. The lemma gives $\beta(G)>\tau_n$, contrary to
our choice of $G$.

We conclude that $|B|=1$.
Thus, $Y$ consists of a single edge on its support, and
$X$ is not a star on its support.
Since the edges of $Y$ correspond precisely to the
dominating edges of $G$, the graph $G$ has a unique
dominating edge.
\end{proof}

\subsection{The final contradiction}

By Theorem~\ref{single}, we may assume, after replacing $G$
by $\Gb$ if necessary, that $Y$ consists of a single edge $ab$.
Let $g$ be a Fiedler vector of $\Gb$ and write
$\gamma=\lambda_2(\Gb)$. By Lemma~\ref{lem:path}, every pair
where $g$ attains its maximum and minimum is at distance three
in $\Gb$. Since $ab$ is the only such pair, we may choose the
sign of $g$ so that $a$ is its unique maximum and $b$ its unique
minimum.

By Lemma~\ref{lem:disjoint}, $a$ and $b$ are isolated in $X$.
Thus $w_{ab}=0$, while $w_{aj},w_{bj}\geq 1$ for every
$j\notin\{a,b\}$. By \eqref{eq:complement},
$K_Gg=\gamma(n-\gamma)g$. Subtracting the coordinate equations
at $a$ and $b$ gives
\begin{align*}
 \gamma(n-\gamma)(g_a-g_b)
 &=\sum_{j\notin\{a,b\}}
   \bigl[w_{aj}(g_a-g_j)+w_{bj}(g_j-g_b)\bigr]\\
 &\geq (n-2)(g_a-g_b).
\end{align*}
Since $g_a>g_b$, we obtain $\gamma(n-\gamma)\geq n-2$.
But $0<\gamma\leq\beta(G)\leq\tau_n<n/2$, the function
$t\mapsto t(n-t)$ is strictly increasing on this interval,
and $\tau_n(n-\tau_n)=n-2$. Hence $\gamma=\beta(G)=\tau_n$,
and equality holds in the displayed estimate.

For every $j\notin\{a,b\}$, both differences $g_a-g_j$ and
$g_j-g_b$ are strictly positive. Equality therefore forces
$w_{aj}=w_{bj}=1$ for every such $j$. Since $w_{ab}=0$, it follows
that
\[
   K_G(e_a-e_b)=(n-2)(e_a-e_b).
\]
The coordinates of $e_a-e_b$ sum to zero, so
$e_a-e_b\in\ker S_G=W_G$. Lemma~\ref{lem:two-sparse-distance}
now shows that $G$ is a generalized bull, contradicting the
choice of $G$ as a counterexample. This proves the lower bound
and the equality characterization in Theorem~\ref{main} for every
$n\geq 4$.

\end{document}